\documentclass[a4paper,oneside, reqno, 12pt]{amsart}
\usepackage[top=3.25cm,bottom=3.25cm,left=3.25cm,right=2.75cm]{geometry}

\newtheorem{question}{Question}
\theoremstyle{definition}

\theoremstyle{remark}

\numberwithin{equation}{section}

\usepackage[normalem]{ulem}

\usepackage{soul,xcolor}

\theoremstyle{plain}
\newtheorem{theorem}{Theorem}[section]

\newtheorem{lemma}[theorem]{Lemma}

\theoremstyle{definition}
\newtheorem{definition}[theorem]{Definition}

\theoremstyle{remark}

\begin{document}	
	\title[]{Action of Elementary orthogonal group on Non-singular vectors}
	

	\author{Gayathry Pradeep}
	\address{Department of Mathematics\\
		Cochin University of Science and Technology\\
		Cochin University P.O.\\
		Cochin 682022, Kerala\\
		India}
	\email{gayathrypradeep221b@gmail.com}

	\begin{abstract}
		In this article, we prove the Relative Local-Global Principle for the DSER elementary orthogonal group over a graded ring $R$ and we study the action of DSER elementary orthogonal group on the non-singular elements. We also prove a Local-global principle for the action of DSER elementary orthogonal group on unimodular polynomial vectors and generalise it to a graded ring.
	\end{abstract}



	\maketitle
	\setstcolor{red}

	\section{Introduction}
	In 1976, following the independent proofs of the {\it Serre's conjecture}, (commonly known as Quillen-Suslin Theorem) by A. A. Suslin and D. Quillen, a simpler proof of the same was given by L. N. Vaserstein. This proof depend on the core ideas of Quillen's method, {\it the calculus of unimodular rows}, the Local-Global techniques and the action of general linear groups on unimodular polynomial vectors. In \cite{Vaserstein1986}, L.N. Vaserstein proved the following theorem:
	\begin{theorem}Let $R$ be a commutative ring, and $f=(f_1,f_2,\cdots f_n)\in {\rm Um}_n(R[t])$. If $f(t)\equiv f(0)$ over $R_m[t]$ for all maximal ideals $\mathfrak{m}\subseteq R$, then $f(t)\equiv f(0)$ over $R[t]$.
		\end{theorem} 
		
		The orthogonal analog of this Theorem is proposed in the Ph.D Thesis of R. A. Rao titled `{\it Patching Techniques in Algebra – Stability Theorems for Overrings of Polynomial Rings and Extendability of Quadratic Modules with Sufficient Witt Index}' as follows:
		
		\begin{question}
			Is there a Local-Global Principle for the action of ${\rm EO}_R(Q,\mathbb{H}(R)^m)\otimes R[T]$ on non-singular elements? Explicitely, let $(Q,q)$ be a quadratic $R$-space and let $\omega\in M[T]$ be nonsingular. Assume that for all maximal ideal $\mathfrak{m}\in {\rm Max}(R)$ there exists a $\sigma_{\mathfrak{m}} \in {\rm EO}_R(Q,\mathbb{H}(R)^m)\otimes R[T]$ such that $\sigma_{\mathfrak{m}}(\omega)=\omega(0)$. Does there exist a $\sigma \in {\rm EO}_R(Q,\mathbb{H}(R)^m)\otimes R[T]$ with $\sigma(\omega)=\omega(0)$.
			
			\end{question}
			
The theorem is proved affirmatively by A. A. Ambily which she refers to as the {\it Action Version Principle} in her Ph.D thesis entitled `{\it K-Theory of quadratic modules: A study of Roy's elementary orthogonal group}' as follows:

	\begin{theorem}[\cite{Ambily2019}, Theorem~ 6.10]\label{Actionversiongeneral}
	Let $R$ be a commutative ring and $d$ be it's generalised dimension function on ${\rm Spec}(R)$. Let $(Q,q)$ be a free quadratic $R$-space of rank $n$ and $P$ be a free $R$-module of rank $m$. Define $M=Q\perp \mathbb{H}(P)$, where $rank(P)\geq d(R)+1$. Let $\omega$ be a non-sigular element in $Q\perp \mathbb{H}(P)\otimes R[X]$ such that $\omega \equiv \omega(0)$ {\rm (}mod ${\rm EO}_{(R)}(Q\perp\mathbb{H}(P)))\otimes R_{\mathfrak{m}}[X] ${\rm )}. Then $\omega \equiv \omega(0)$ {\rm (}mod  ${\rm EO}_{(R)}(Q\perp\mathbb{H}(P)))\otimes R[X])$\rm{)}. 
\end{theorem}

	In this paper, we extend this theorem to the elementary orthogonal group over graded rings.
	
	\section{Preliminaries}

	Throughout this paper, $R$ denotes a  commutative Noetherian ring with unity in which $2$ is invertible unless otherwise stated. A quadratic form on an $R$-module $M$ is a function $q:M\to R$ which  satisfies the following conditions. (i) $q(rx)=r^2x \; {\rm for } \; r\in {R}$ and (ii) $q(x+y)-q(x)-q(y)$ is a bilinear form on $M\times M$ to $R$. The associated bilinear form of $q$ given by the above expression (ii) is denoted by $\langle \ ,\ \rangle_q$. 
	
	\vspace{1mm}
	
	A bilinear form $\langle \ ,\ \rangle$ on a quadratic module $M$ is said to be non-degenerate if $ \langle x,y \rangle =0$ for all $y \in M$ implies $ x=0$. The quadratic form is said to be non-degenerate if the associated bilinear form is non-degenerate. For an element $v\in M$, the element $q(v)$ is called the \emph{norm} of $v$. An element $v$ is said to be \emph{non-singular} if $q(v)$ is a unit in $R$. A quadratic $R$-space $M$ is a finitely generated projective $R$-module with a non-degenerate quadratic form $q$ on it. A transformation $\sigma$ on $M$  such that $\langle \sigma x, \sigma y \rangle_q=\langle x, y \rangle_q $ is called an {\it orthogonal transformation}. The group generated by the orthogonal transformations on $M$ is {\it the orthogonal group} and is denoted by ${\rm O}_{R}(M)$. Let $Id$ denote the identity element transformation group ${\rm O}_{R}(M)$.
	
	\begin{definition}
	A ring $R$ is said to be {\it graded} if $R$ admits a direct sum decomposition into additive groups as $$R=R_0 \oplus R_1 \oplus R_2 \oplus \cdots, $$ such that $R_nR_m \subseteq R_{n+m}$ for all $m, n \geq 0$. The group $R_i$ is said to be the homogeneous component in $R$ of degree $i$.
	\end{definition}

{\it Swan-Weibel Homotopy Trick} is an important tool while studying the functorial maps from the category of rings to category of abelian groups. We use this idea in generalising the results we obtained for polynomial rings to Graded rings. The core idea is the existance of a map $h$ from the graded ring $R$ to $R[X]$ defined as $$h(r_0+r_1+\cdots+r_n)=r_0+r_1X+\cdots+r_nX^n.$$
This map is known as {\it Swan-Weibel map}. This map is a graded homomorphism if we consider the natural grading of the polynomial ring. A detailed literature of this idea can be obtained in \cite{TYLam2005}. 

\vspace{2mm}
Let  $h(r)(a)$ is the evaluation of the polynomial $h(r)$ at $X=a$. That is $$h(r)(a)=r_0+r_1a+\cdots+r_na^n.$$
Let $Q_0$ be a quadratic $R_0$-space and let $Q=Q_0\otimes R$. Then there is a graded structure on  ${\rm Aut}(Q)$ as $\alpha=\alpha_1+\alpha_2+\cdots+\alpha_n$, where $\alpha_i\in{\rm Aut}(Q_0\oplus R_i)$.

\vspace{2mm}
	Then define $h:{\rm Aut}(M)\rightarrow {\rm Aut}(M)[X]$ as $$\alpha^+(X)=h(\alpha)=h(\alpha_0+\alpha_1+\cdots+\alpha_n)=\alpha_0+\alpha_1X+\cdots+\alpha_nX^n$$

			\begin{definition}[Roy's elementary orthogonal transformations]
				Let $(Q,\langle,\rangle)$ be a quadratic space over $R$,  and $M=Q \perp \mathbb{H}(P)$ for some finitely generated projective $R$-module $P$. Then there is an isomorphism $d_{\langle,\rangle}:Q \to Q^* $, defined as $ d_{\langle,\rangle}(z)(w) = \langle z,w\rangle$, for $z,w \in Q$.
				\vspace{2mm}
				
				Let $\alpha:Q \to P$ be an $R$-linear map. Then, corresponding to $\alpha, $ there exists $\alpha^t:P^* \to Q^*$  defined by $\alpha^t(\phi_p)=\phi_p\circ\alpha $ for $\phi_p \in P^*.$ Now let $\alpha^*:P^* \to Q $ be the map defined to be $\alpha^*:=d_{\langle,\rangle}^{-1}\circ \alpha^t$. Then the orthogonal transformation $E_{\alpha} $ on $M$ is defined as:	\begin{align*}
					&E_{\alpha}(z)= z+\alpha(z) \mbox{\quad  for  \quad } z \in Q,\\
					&E_{\alpha}(x)= x \mbox{\quad  for  \quad } x \in P,\\
					&E_{\alpha}(f)= -\alpha^*(f)-\frac{1}{2}\alpha \alpha^*(f)+f \mbox{\quad  for  \quad } f \in P^*.  
				\end{align*}
				Similarly for an $R$-linear map $\beta:Q \to P^*,$ there exists $\beta^t : P^{**} \to Q^*$ defined by $\beta^t(\phi_p^*)=\phi_p^* \circ \beta$ for $\phi_p^*\in P^{**}.$ Now if we define $\beta^*:P \to Q $ as $\beta^*=d_{\langle,\rangle}^{-1}\circ \beta^t \circ i$, where  $i $ is the natural isomorphism from $P \to P^{**}$. Then the orthogonal transformation $E_{\beta}^* $ on $M$ is defined as:
				\begin{align*}
					&E^*_{\beta}(z)= z+\beta(z) \mbox{\quad  for  \quad } z \in Q,\\
					&E^*_{\beta}(x)= -\beta^*(x)+x-\frac{1}{2}\beta\beta^*(x) \mbox{\quad  for  \quad } x \in P,\\
					&E^*_{\beta}(f)= f \mbox{\quad  for  \quad } f \in P^*.
				\end{align*}
				These transformations preserves the quadratic form on $Q\perp \mathbb{H}(P)$ and are called the DSER elementary orthogonal transformations. The group ${\rm EO}_{R}(Q,\mathbb{H}(P))$ generated by these orthogonal transformations is called DSER elementary orthogonal group and it is a subgroup of the orthogonal group ${\rm O}_R(Q\perp\mathbb{H}(P))$.
				
				\vspace{2mm}
					For an ideal $I$ of $R$, the group generated by $\alpha\in {\rm Hom}(Q,IP)$ and $\beta\in {\rm Hom}(Q,IP^*)$ is called  {\it the true relative DSER elementary orthogonal group} and is denoted as ${\rm EO}_I(Q,\mathbb{H}(P))$. The normal closure of ${\rm EO}_I(Q,\mathbb{H}(P))$ in ${\rm EO}_R(Q,\mathbb{H}(P))$ is called {\it the relative DSER elementary orthogonal group} and is denoted as ${\rm EO}_{(R,I)}(Q,\mathbb{H}(P)).$
				
			\end{definition}
			
				\subsection{The generators of DSER elementary orthogonal transformations on a free quadratic space}
			
						\vspace{2mm}

			Let $Q $ be a free $R$-module of rank $n$ with a bilinear form $\langle \ ,\ \rangle$ on it and let $P$ be a free module of rank $m$. Then $P^*$ will be a free module of rank $m$. Let $\{z_1,z_2,\dots,z_n\} $ and $ \{x_1,x_2,\dots x_m\}$ be the basis of $Q$ and $P$ respectively and $\{f_1,f_2,\dots f_m\}$ be the corresponding dual basis of $P^*.$
			
			\vspace{2mm}

			For $1\leq i \leq m $ and $1\leq j \leq n $, let  $\alpha_{i,j}:Q \rightarrow P$ be defined as $\alpha_{i,j}(z_j)=x_i$ and $\alpha_{i,j}(z_k)=0,  \forall k \neq j$. Similarly for $1\leq i \leq m $ and $1\leq j \leq n $, define  $\beta_{i,j}:Q \rightarrow P^*$ by $\beta_{i,j}(z_j)=f_i$ and $\beta_{i,j}(z_k)=0,  \ \forall k \neq j$.
			
			\vspace{2mm}
			
			Then $\{ \alpha_{i,j}| 1\leq i\leq m, 1\leq j\leq n \}$  generates the group ${\rm Hom}(Q,P)$ and $\{\beta_{i,j}| 1\leq i\leq m, 1\leq j\leq n \}$ generates the group ${\rm Hom}(Q,P^*).$ i.e., for every $\alpha \in {\rm Hom}(P,Q)$ and $\beta \in {\rm Hom}(Q,P^*)$, there exist  $ c_{ij},d_{ij} \in R $ such that 
			$$\alpha = \sum_{i,j}c_{ij}\alpha_{i,j} \quad \text{and}\quad  \beta = \sum_{i,j}d_{ij}\alpha_{i,j}.$$ 
			 By the splitting property of the DSER elementary orthogonal transvections proved by V. Suresh in (\cite{Suresh1994}), it can be verified that $ \{E_{r\alpha_{i,j}},E^*_{r\beta_{i,j}}\}_{r\in R} $ generates the DSER elementary orthogonal group ${\rm EO}_{R}(Q,\mathbb{H}(R))$. Now let us consider the matrix form of the DSER elementary orthogonal matrices.
			
			\vspace{2mm}

			The matrix corresponding to $r\alpha_{i,j}=$ the matrix corresponding to $r\beta_{i,j}= re_{i,j}.$
			
			\vspace{2mm}
			
			Now the matrix corresponding to the bilinear form on $Q$ is 
			
			$$M_{\langle \ ,\ \rangle}=\begin{pmatrix}
				\langle z_1,z_1\rangle &\langle z_1,z_2\rangle &\ldots&\langle z_1,z_i\rangle &\ldots&\langle z_1,z_n\rangle \\
				\langle z_2,z_1\rangle &\langle z_2,z_2\rangle &\ldots&\langle z_2,z_i\rangle &\ldots&\langle z_2,z_n\rangle \\
				\vdots&\vdots&\ddots&\vdots&\ddots&\vdots\\
				\langle z_n,z_1\rangle &\langle z_n,z_2 \rangle &\ldots&\langle z_n,z_i\rangle &\ldots&\langle z_n,z_n\rangle \\
			\end{pmatrix}.$$
			
			\vspace{2mm}

			Let $D=(d_{i,j})=M_{\langle \ ,\ \rangle}^{-1}.$ Then the matrix corresponding to 
			
			$$\alpha_{i,j}^* = D \circ \alpha_{i,j}^t =\begin{pmatrix}
				d_{11}&d_{12}&\ldots&d_{1j}&\ldots&d_{1n}\\
				d_{21}&d_{22}&\ldots&d_{2j}&\ldots&d_{2n}\\
				\vdots&\vdots&\ddots&\vdots&\ddots&\vdots\\
				d_{n1}&d_{n2}&\ldots&d_{nj}&\ldots&d_{nn}\\
			\end{pmatrix}e_{i,j}^t = \begin{pmatrix}
				0&0&\ldots&d_{1j}&\ldots&0\\
				0&0&\ldots&d_{2j}&\ldots&0\\
				\vdots&\vdots&\ddots&\vdots&\ddots&\vdots\\
				0&0&\ldots&d_{nj}&\ldots&0\\
			\end{pmatrix}$$ 

			\vspace{2mm}
			
			Now by the definition,
			
			\begin{align*}
				E_{r\alpha_{i,j}}(z_k)&= z_k+r\alpha_{i,j}(z_k)= z_k+rx_i\delta_{j,k} \mbox{\quad  for  \quad } z_k \in Q,\\
				E_{r\alpha_{i,j}}(x_k)&= x_k \mbox{\quad  for  \quad } x_k \in P,\\
				E_{r\alpha_{i,j}}(f_k)&= -r\alpha_{i,j}^*(f_k)-\frac{r^2}{2}\alpha_{i,j} \alpha_{i,j}^*(f_k)+f_k\\&=-r\sum_{l=1}^{n}d_{lj}z_l \delta_{i,k}-\frac{r^2}{2}d_{jj}x_{i} \delta_{i,k}+f_k \mbox{\quad  for  \quad } f_k \in P^*.
			\end{align*}
			
			\vspace{2mm}
			
			\noindent Then the matrix corresponding to $E_{r\alpha_{i,j}}$ is
			
			\vspace{2mm}
			
			$$\begin{pmatrix}
				I_{n\times n} &{\bf 0} &-r\alpha^*_{i,j}\\
				r\alpha_{i,j}&I_{m\times m}&-\frac{r^2}{2}e_{i,j}\alpha^*_{i,j}\\
				{\bf 0}&{\bf 0}&I_{m \times m}\\
			\end{pmatrix}.$$
			
			\vspace{2mm}
			
			Similarly for $E_{r\beta_{i,j}}$, we get the matrix corresponding to $E_{r\beta_{i,j}}$ to be
			
			$$\begin{pmatrix}
				I_{n\times n}  &-r\beta^*_{i,j}&{\bf 0}\\
				{\bf 0}&I_{m \times m}&{\bf 0}\\
				r\beta_{i,j}&-\frac{r^2}{2}e_{i,j}\beta^*_{i,j}&I_{m\times m}\\
			\end{pmatrix}.$$
			
			\vspace{4mm}

			We now recall the notion of a generalised dimension function, which provides an invariant of the ring that captures certain structural properties of its prime spectrum.

					\begin{definition}[Generalised dimension function]Given the set $\mathfrak{P}$ of prime ideals and a function $\delta:\mathfrak{P}\rightarrow \mathbb{N}\cup\{0\} $, define the partial order $<$ as $P<Q$ if $P\subseteq Q$ and $\delta(P)\geq \delta(Q)$ for $P,Q\in \mathfrak{P}$. The function $\delta:\mathfrak{P}\rightarrow \mathbb{N}\cup\{0\} $ is called generalisd dimension function (g.d.f.) on $\mathfrak{P}$, if for any ideal $I$ of $R$, $V(I) \cap P$ has only finite number of minimal elements with respect to the relation $<$. The ring $R$ is said to have g.d.f. $d$ if $d={ \rm Min}\underset{\mathfrak{P}\in {\rm Spec}(R)}{(\rm  Max\;   \delta(P) ) }$.
				\end{definition}
		
			\vspace{2mm}
				A. A. Ambily and R. A. Rao proved the first version of the Local-Global principle for the DSER elementary orthogonal group in \cite{AARR2014}. The most general case of the theorem is proved in  \cite{AmbilyRao2020} as follows:
					
					\begin{theorem}[{\cite[Theorem~3.10]{AmbilyRao2020}, {\it Local-Global Principle}}]\label{ALG} 
						\noindent Let $(Q,q)$ be a quadratic $R$-space of rank $n\geq 1$ and $P$ be a finitely generated projective $R$ module of rank $m\geq 2$ and $M=Q\perp\mathbb{H}(P)$. Let $\alpha(X) \in \rm{ O}_{R[X]}(M[X])$ with $\alpha(0) = Id$. Assume that for all maximal ideal $\mathfrak{m}$ of $R$, the  quadratic space $M_{\mathfrak{m}}$ is isomorphic to $R_{\mathfrak{m}}^{n+2m}$ with the matrix corresponding to the bilinear form is  $q_{\mathfrak{m}} \perp \widetilde{\phi}_{2m}.$ If for all maximal ideals $\mathfrak{m}$ of $R, \alpha(X)_{\mathfrak{m}} \in \rm{ EO}_{R_{\mathfrak{m}}[X]}(Q_{\mathfrak{m}}[X],\mathbb{H}(R_{\mathfrak{m}}[X])^m)$, then $\alpha(X) \in
						\rm{ EO}_{R[X]}(Q[X],\mathbb{H}(P[X]))$.

					\end{theorem}

				In \cite{GPAA2023}, the authors defined the relative DSER elementary orthogonal group and the Dilation Principle for the relative DSER elementary orthogonal group as follows:

				\begin{theorem}\label{dilation} \label{RelativeDilation}
					Let $R$ be a commutative ring in which $2$ is invertible. Let $(Q,q)$ be a quadratic $R$-space of rank $n \geq 1$,  $P$ be a finitely generated projective $R$-module of rank $m$ and $M=Q\perp \mathbb{H}(P)$. Let $s\in R$ be a non-nilpotent element such that $Q_s$ and $P_s$ are free modules. Also, assume that the matrix corresponding to $Q_s$ is diagonal and the matrix corresponding to $\mathbb{H}(P_s)$ is $\widetilde{\phi}_{2m}.$ Let $\alpha(X) \in \rm{ O}_{(R[X],I[X])}(M[X])$ with $\alpha(0)=Id$ and suppose $\alpha(X)_s\in \rm{ EO}_{(R_s[X],I_s[X])}(M_s[X])$, then there exists $\hat{\alpha}(X) \in \rm{ EO}_{(R[X],I[X])}(M[X])$ and $l>>0$ such that $\hat{\alpha}(X)$ localizes to $\alpha(bX)$ for some $b\in (s^l)$ and $\hat{\alpha}(0)=Id$.
				\end{theorem}
				
				The Local-Global Principle corresponding to the Dilation Principle in the relative case is stated as follows:
				
				 \begin{theorem}[Relative local-global principle]\label{RLG}
					Let $Q$ be a quadratic $R$-space of rank $n\geq 1$ and  $P$ be a finitely generated projective module of rank $m\geq 2$ and $M=Q\perp \mathbb{H}(P)$ and let $\alpha(X) \in {\rm O}_{R[X]}(M[X])$. If for all maximal ideals $\mathfrak{m}$ of $R$, $\alpha_{\mathfrak{m}}(X) \in {\rm EO}_{(R_\mathfrak{m}[X],I_{\mathfrak{m}}[X])}(Q_{\mathfrak{m}}[X],\mathbb{H}(P_{\mathfrak{m}}[X]))$, with $\alpha(0)=Id$, then $$\alpha(X) \in {\rm EO}_{(R[X],I[X])}(Q[X],\mathbb{H}(P[X])).$$
				\end{theorem}

					\section{The Relative Local-Global Theorem for the graded ring}
					In this section we prove the Dilation Principle and the corresponding Local-Global Principle for the quadratic space $Q$ over a $R_0$.  This gearalizes all the existing Local-Global Principles proved in the case of the DSER elementary orthogonal group.
					
					\begin{theorem}[Dilation Lemma]\label{gradedDilation}
						Let $Q$ be a quadratic $R_0$-space and $P$ be a finitely generated projective $R_0$-module and let $M=(Q\perp \mathbb{H}(P))\otimes_{R_0} R $. Let $I$ be an ideal of $R_0$. Let $\alpha \in {\rm Aut}(M)$ with $\alpha^+(0)=Id$. Suppose $s$ be a non-nilpotent element in $R_0$ and $\alpha_s \in {\rm EO}_{({R_0}_s,I_s)}(M_s)$. Then there exists $\tilde{\alpha} \in {\rm EO}_{(R,I)}(M)$ such that $\tilde{\alpha}$ localises to $\alpha^+(b)$ for $b\in (s^l)$ for $l>>0$ and $\tilde{\alpha}^+(0)=id$.
					
					\end{theorem}
					
					\begin{proof}
						For the given  $\alpha  \in  {\rm Aut}(M)$ define the transformation $\alpha(X):=h(\alpha)(X)\in {\rm Aut}(M[X]) $. It is given that $\alpha_s \in {\rm EO}_{({R_0}_s,I_s)}(M_s)$, which implies the transformation $\alpha(X)_s\in {\rm EO}_{({R_0}_s[X],I_s[X])}(M_s[X])$. Now by applying the Dilation principle of the relative DSER elementary orthogonal group (Theorem \ref{RelativeDilation}), there exist $\tilde{\alpha}(bX)\in {\rm EO}_{(R,I)}(M[X])$ with $\tilde{\alpha}(0)=id$, $b\in(s^l)$ such that $\tilde{\alpha}(X)$ localises to $\alpha(X)$. Now by taking $X=1$, we get the required result.
						\end{proof}
						
						The corresponding Local-Global Principle is obtained as follows:
						
					\begin{theorem}[Local-Global Principle]Let $Q$ be a quadratic $R_0$-space and $P$ be a finitely generated projective $R_0$-module and let $M=(Q\perp \mathbb{H}(P))\otimes_{R_0} R $. Let $I$ be an ideal of $R_0$. Let $\alpha \in {\rm Aut}(M)$ with $\alpha^+(0)=Id$. Suppose for every maximal ideal $\mathfrak{m} $ of $R_0$ if $\alpha_{\mathfrak{m}}\in {\rm EO}_{({R_0}_{\mathfrak{m}},I_{\mathfrak{m}})}(M_{\mathfrak{m}})$. Then  $$ {\alpha} \in {\rm EO}_{(R,I)}(M).$$
						\end{theorem}
						
						\begin{proof}
							Let $\mathfrak{m}$ be a maximal ideal of $R_0$. Then choose $s_{\mathfrak{m}} \in R_0$ such that $\alpha_{s_\mathfrak{m}}\in {\rm EO}_{({R_0}_{s_\mathfrak{m}},I_{s_\mathfrak{m}})}(M_{s_\mathfrak{m}})$. Now define $$\beta(X,Y):=\alpha^+(X+Y)\alpha^+(X)^{-1}\in {\rm Aut}({M[X,Y]}).$$ Then $\beta_{s_{\mathfrak{m}}}\in {\rm EO}_{(R_{s_{\mathfrak{m}}},I_{s_{\mathfrak{m}}})}(Q_{s_{\mathfrak{m}}},\mathbb{H}(P_{s_{\mathfrak{m}}}))$ $\beta^{+}(0)=Id$. Then by Theorem \ref{gradedDilation}, there exists $\tilde{\beta}$ such that $\beta=\beta^+(b_{\mathfrak{m}})\in {\rm EO}_{(R_0,I)}(Q,\mathbb{H}(P)).$

							 Such $s_{_\mathfrak{m}}$'s generate $R$. That is for $1\leq i \leq r$ there exists $b_{\mathfrak{m}_i}\in (s_{\mathfrak{m_i}})$ such that $\sum_{j=1}^{r}b_{\mathfrak{m}_j}=1$. Then 
							 \begin{align*} \beta^+(b)&=\beta^+\left(\sum_{j=1}^{r}b_{\mathfrak{m}_j}b\right)\\
							 	&=\beta^+\left(\sum_{j=1}^{r}b_{\mathfrak{m}_j}b\right)\cdot\beta^+\left(\sum_{j=2}^{r}b_{\mathfrak{m}_j}b\right)^{-1}\cdot\beta^+\left(\sum_{j=2}^{r}b_{\mathfrak{m}_j}b\right)\cdots\beta^{+}\left(b_{\mathfrak{m}_r}\right)^{-1} \cdot \beta^{+}\left(b_{\mathfrak{m}_r}\right)\\\
							 	&=\prod_{i=1}^{r-1}\beta^+(b_{\mathfrak{m}_i})\beta^+(b_{\mathfrak{m}_r})\\
							 \end{align*}
							\end{proof}
					
					\section{The action of the DSER elementary orthogonal group on Unimodular elements}
In this section, we extend the {\it Action Version Principle} proved for the DSER elementry orthogonal group over polynomial ring over a commutative ring to the graded ring. In \cite{Vaserstein1976}, L. N. Vaserstein proved the following theorem on the action of the general linear group on unimodular polynomial vectors. We begin by establishing the relative orthogonal version of the above theorem as follows:
\begin{lemma} \label{VasersteinTheorem}
	Let $S$ be a multiplicatively closed set in $R$ and $I$ be an ideal of $R$ with $n+2m\geq 5$. Let $\theta(X)\in {\rm Um}(M[X])$ with $\theta(X)\in \theta(0){\rm EO}_{(R_{S}[X],I_{S}[X])}(M_{S}[X])$. Then there is an $s\in S$ such that for any $r \in  R$, $$\theta (X+rsT)\in \theta(X){\rm EO}_{(R[X],I[X])}(M[X]).$$ 
	\end{lemma}
	
	\begin{proof}
		
		Let $\alpha(X) \in {\rm EO}_{(R_{S}[X],I_{S}[X])}(M_{S}[X])$ as $\theta(X)\alpha(X)=\theta(0)$. Define the transformation $\eta(X,T)\in {\rm EO}_{(R_{S}[X,T],I_{S}[X,T])}(M_{S}[X,T]) $ as $$\eta(X,T)=\alpha(X+T)\alpha(X)^{-1}.$$ Then it is easy to see that \begin{align*}
			\theta(X+T)\eta(X,T)&=\theta(X+T) \alpha(X+T) \alpha(X)^{-1}\\
			&=\theta(0)\alpha(X)^{-1}\\
			&=\theta(X).
			\end{align*}
			
			That is, we obtain, $\theta(X+T)\eta(X,T)-\theta(X)=0$ in $M_S[X,T]$.

			Now by applying Theorem \ref{RelativeDilation}, on ${\eta}(X,T)$, there exists a transformation $\tilde{\eta}(X,T)$ in ${\rm EO}_{(R[X,T],I[X,T])}(M[X,T])$ with $\tilde{\eta}(X,0)=Id$ and $\tilde{\eta}(X,T)$ localises to $\tilde{\eta}(X,sT)$ for some $s\in S$.
			
			That is,
			
			$$\theta(X+sT)\tilde{\eta}(X,T)-\theta(X)=T\beta(X,T)$$ for some $\beta(X,T)\in M[X,T]$ that localises to $0$. Thus, for any $r\in R$, there is some $s'\in S$ such that  $$\theta(X+rss'T)\tilde{\eta}(X,rs'T)-\theta(X)=Trs'\beta(X,as'T).$$\end{proof}
		
		\vspace{2mm}

		The following theorem is proved by R. Parimala in \cite{Parimala}, which generalises a theorem proved by A. Roy in \cite{Roy1968}. 
		\vspace{2mm}

		\begin{theorem}[\cite{Parimala}, Theorem 3.1]\label{ParimalaTheorem}
			Let $R$ be a commutative ring and $d$ be a generalised dimension function on ${\rm Spec} R$. Let ($Q,q$) be a quadratic $R$-space and let $P$ be a finitely generated projective $R$-module of rank $\geq d(R) + 1$. Let $w= (z,x,f)\in Q\perp \mathbb{H}(P) $ such that $q'(w) = q(z) + f(x)$ is a unit in $R$. Then there exists $\eta= E_{\alpha_1}\cdot E_{\alpha_2}\cdots E_{\alpha_n} \in {\rm EO}_R(Q,\mathbb{H}(P))$ such that $ \eta (z,x,f) = (z',x',f')$ with $x'$ is unimodular in $P$.
			\end{theorem}
			
			Now we can prove {\it Action Version} of the DSER elementary orthogonal group on quadratic spaces over a polynomial ring over a commutative ring $R$. This theorem is a generalization of Theorem \ref{Actionversiongeneral}, where the theorem is proved for a free quadratic space.
  
     \begin{theorem} \label{ActionVersionPrelim}
     	Let $R$ be a commutative ring and $d$ be it's generalised dimension function on ${\rm Spec}(R)$. Let $(Q,q)$ be a quadratic $R$-space and $P$ be a finitely generated projective $R$-module. Define $M=Q\perp \mathbb{H}(P)$, where $rank(P)\geq d(R)+1$. Let $\omega$ be a non-sigular element in $Q\perp \mathbb{H}(P)\otimes R[X]$ such that $\omega \equiv \omega(0)$ {\rm (}mod ${\rm EO}_{(R)}(Q\perp\mathbb{H}(P)))\otimes R_{\mathfrak{m}}[X] ${\rm )}. Then $\omega \equiv \omega(0)$ {\rm (}mod  ${\rm EO}_{(R)}(Q\perp\mathbb{H}(P)))\otimes R[X])$\rm{)}. 
\end{theorem}
\begin{proof}
	Let $\omega$ be a non-singular element in $Q\perp\mathbb{H}(P)$. Then  by Theorem \ref{ParimalaTheorem}, there exists an orthogonal transformation $\eta$ such that $\eta(\omega)$ is unimodular.
	
	Now let $\omega(X)\in {\rm Um}(M[X])$. Let $\mathfrak{m}$ be any maximal ideal of $R$. Then by Theorem \ref{VasersteinTheorem}, there exists $s_k\in S:= R\setminus\mathfrak{m}$ such that $\omega(X+rs_kT)\in \omega(X){\rm EO}_{R[X]}(M[X])$ and the ideal generated by such $s_k$'s is $R$. That is, for  $s_{k_1},s_{k_2},\cdots,s_{k_l} \in S$, there exist elements $r_{k_1},r_{k_2},\cdots,r_{k_l}\in R$  such that  $s_{k_1}r_{k_1}+s_{k_2}r_{k_2}+\cdots+s_{k_l}r_{k_l} =1$.
	
	Thus
	\begin{align*} \omega(X)&=\omega(s_{k_1}r_{k_1}X+s_{k_2}r_{k_2}X+\cdots+s_{k_l}r_{k_l} X)\\
		&\in \omega(s_{k_2}r_{k_2}X+\cdots+s_{k_l}r_{k_l} X){\rm EO}_{R}(Q,\mathbb{H}(P))\otimes R[X]\\
		&\vdots\\
		&\in \omega(0){\rm EO}_R(Q,\mathbb{H}(P))\otimes R[X].\\
 \end{align*}
 
 Hence the theorem.
\end{proof}

\vspace{2mm}

Now we prove the {\it Action Version Theorem} for the DSER elementary orthogonal group over a graded ring $R= \bigoplus\limits_{i=0}^{\infty}R_i$ with $R_0$ be a noetherian ring ($R$ need not be noetherian).

\begin{theorem} 
	Let $R$ be a commutative graded ring and $d$ be it's generalised dimension function on ${\rm Spec}(R_0)$. Let $(Q,q)$ be a quadratic $R_0$-space and $P$ be a finitely generated projective $R_0$-module. Define $M=Q\perp \mathbb{H}(P)$, where $rank(P)\geq d(R_0)+1$. Let $\omega$ be a non-sigular element in $Q\perp \mathbb{H}(P)\otimes R$ such that $\omega \equiv \omega(0)$ {\rm (}mod ${\rm EO}_{(R_0)}(Q\perp\mathbb{H}(P)))\otimes R_{\mathfrak{m}} ${\rm )} for every maximal ideal $\mathfrak{m}$ of $R_0$. Then $\omega \equiv \omega(0)$ {\rm (}mod  ${\rm EO}_{(R_0)}(Q\perp\mathbb{H}(P)))\otimes R)$\rm{)}. 
\end{theorem}
\begin{proof}
	
	Let $w\in {\rm Um}(M\otimes_{R_0} R)$.  Define $\omega(X):=h(\omega)\in  {\rm Um}(M\otimes_{R_0}R[X])$. Now by the assumption, given any maximal ideal $\mathfrak{m}$ of $R_0$, we have $\omega(X)=\omega(0)$ {\rm (}mod ${\rm EO}_{(R_0,I)}(Q\perp\mathbb{H}(P)))\otimes R_{\mathfrak{m}} ${\rm )}. There for by the Theorem \ref{ActionVersionPrelim}, we have $\omega(X)\equiv\omega^+(0)$ {\rm (}mod  ${\rm EO}_{(R_0)}(Q\perp\mathbb{H}(P)))\otimes R_0[X])$\rm{)}. Taking $X=1$, we get the required result. 
	

	\end{proof}
	
	\vspace{2mm}

	\noindent \textbf{Future Problems:} Generalize all the results of the DSER elementary orthogonal group proved over polynomial ring to graded rings. This includes the study of the  extendability of quadratic spaces over graded ring. 
	
	\vspace{2mm}

	\noindent \textbf{Acknowledgment:}
	The author gratefully acknowledges Dr. Ambily A. A. and Dr. Aparna Pradeep V. K. for their helpful suggestions and constructive comments, which contributed to the improvement of this work.
	
	\vspace{2mm}

\end{document}